\documentclass[reqno, 11pt]{article}

\usepackage{enumerate}
\usepackage{needspace}
\usepackage{latexsym}
\usepackage{amsmath}
\usepackage{amsfonts}
\usepackage{amsthm}
\usepackage{amssymb,mathtools}
\usepackage{newlfont}
\usepackage{graphics}
\usepackage{color}
\usepackage{float}
\usepackage{diagbox}
\usepackage{tocloft}
\usepackage{titlesec}
\usepackage{booktabs,array,longtable,enumitem,microtype}
\usepackage{extpfeil}
\usepackage{centernot}

\usepackage[linesnumbered,ruled,vlined]{algorithm2e}
\usepackage{url}

\usepackage[margin=1in]{geometry}

\usepackage{tabularx}
\usepackage[T1]{fontenc}
\usepackage{lmodern}
\usepackage{rotating}
\usepackage{multirow}
\usepackage{extarrows}
\usepackage[sort,compress,numbers]{natbib}
\usepackage[utf8]{inputenc}
\usepackage{xcolor}
\usepackage{listings}
\usepackage{aliascnt}
\usepackage[pagebackref,colorlinks=true,linkcolor=blue,citecolor=red,urlcolor=blue]{hyperref}
\usepackage[nameinlink,noabbrev,capitalize]{cleveref}
\numberwithin{equation}{section}

\setlist[enumerate]{label=\textup{(\roman*)},leftmargin=*}
\newtheorem{theorem}{Theorem}[section]
\newaliascnt{proposition}{theorem}
\newtheorem{proposition}[proposition]{Proposition}
\aliascntresetthe{proposition}
\newaliascnt{lemma}{theorem}

\aliascntresetthe{lemma}
\newaliascnt{corollary}{theorem}
\newtheorem{corollary}[corollary]{Corollary}
\aliascntresetthe{corollary}

\theoremstyle{definition}
\newaliascnt{definition}{theorem}

\aliascntresetthe{definition}
\newaliascnt{remark}{theorem}
\newtheorem{remark}[remark]{Remark}
\aliascntresetthe{remark}
\newaliascnt{example}{theorem}
\newtheorem{example}[example]{Example}
\aliascntresetthe{example}
\newaliascnt{conjecture}{theorem}
\newtheorem{conjecture}[conjecture]{Conjecture}
\aliascntresetthe{conjecture}
\newaliascnt{question}{theorem}

\aliascntresetthe{question}
\newaliascnt{problem}{theorem}

\aliascntresetthe{problem}
\newaliascnt{alg}{theorem}

\aliascntresetthe{alg}

\allowdisplaybreaks[4]

\SetKwInput{KwInput}{Input}
\SetKwInput{KwOutput}{Output}

\newcommand{\R}{\mathbb R}
\newcommand{\Z}{\mathbb Z}

\DeclareMathOperator{\conv}{conv}

\DeclareMathOperator{\lk}{lk}

\title{Gal's conjecture for the $h^*$-polynomials of Gorenstein polytopes}

\author{Feihu Liu$^{\color{blue} \dag}$ and Jinlong Tang$^{\color{blue} \S}$
\\[2mm]
{\small $^{\color{blue} \dag}$ Center for Combinatorics, LPMC,}\\[-0.8ex]
{\small Nankai University, Tianjin 300071, P.R.~China}\\
{\small $^{\color{blue} \S}$ School of Mathematical Sciences,}\\[-0.8ex]
{\small Capital Normal University, Beijing, 100048, P.R.~China}\\
{\small {\color{blue} $^\dag$} Email address: \url{liufeihu7476@163.com}}\\
{\small {\color{blue} $^\S$} Email address: \url{jinlong\_tang@cnu.edu.cn}}\\
}

\date{\today}

\begin{document}

\maketitle

\begin{abstract}
Motivated by Gal's conjecture, Ferroni and Higashitani conjectured that the $h^*$-polynomial of a Gorenstein lattice polytope admitting a regular unimodular flag triangulation is $\gamma$-positive. Inspired by Choi's recent proof of the Gal's conjecture, we prove that the regularity assumption in the Ferroni--Higashitani conjecture can be omitted. For any unimodular triangulation of a Gorenstein lattice polytope $P$, we express the $h^*$-polynomial of $P$ as a sum of monomial multiples of the $h$-polynomials of the links of certain interior faces. Consequently, we deduce that the $h^*$-polynomial of $P$ is $\gamma$-positive whenever all the links occurring in the sum are flag.
\end{abstract}

\noindent
\begin{small}
\emph{2020 Mathematics Subject Classification}: Primary 52B20; Secondary 05A15, 05E45, 52B11, 52B12.
\end{small}

\noindent
\begin{small}
\emph{Keywords}: Gorenstein polytope; $h^*$-polynomial; Unimodular triangulation; Flag triangulation; $\gamma$-positivity.
\end{small}


\section{Introduction}

Let $P\subset\R^d$ be a $d$-dimensional \emph{lattice polytope}, i.e., the convex hull of finitely many points of $\Z^d$.
For a polytope of lower dimension, we work in its affine hull with the induced lattice. 
By Ehrhart's theorem~\cite{Ehr62}, the \emph{lattice point enumerator} $\#(mP\cap\Z^d)$ is a polynomial in the nonnegative integer $m$ of degree $d$, where $mP=\{mx\mid x\in P\}$. Thus the \emph{Ehrhart series} of $P$ is of the form
\begin{equation}\label{intro:eq:ehrhart}
 \sum_{m=0}^{\infty}\#(mP\cap\Z^d)t^m =\frac{h_P^*(t)}{(1-t)^{d+1}},
\end{equation}
where $h_P^*(t)$ is a polynomial of degree at most $d$, called the \emph{$h^*$-polynomial} of $P$.

A polynomial $f(t)$ of degree $s$ is \emph{palindromic} if $t^sf(t^{-1})=f(t)$. 
A lattice polytope $P$ is \emph{Gorenstein} if and only if $h_P^*(t)$ is palindromic \cite{Hibi1992}. 
In this case, the least positive integer $r$ for which $rP$ contains an interior lattice point is called the \emph{index} of $P$, and $\deg h_P^*=d+1-r$ (see Nill~\cite[Sections~1.3 and~1.4]{Nill24} or \cite[Page 98]{BeckRobins}).
Every palindromic polynomial $f(t)$ of degree $s$ has a unique expansion
\begin{equation}\label{intro:eq:gamma}
 f(t)=\sum_{j=0}^{\lfloor\frac{s}{2}\rfloor}\gamma_jt^j(1+t)^{s-2j}.
\end{equation}
We say that $f(t)$ is \emph{$\gamma$-positive} if $\gamma_j\geq0$ for all $0\leq j\leq\lfloor\frac{s}{2}\rfloor$.

A \emph{simplex} is the convex hull of an affinely independent set of points. 
A \emph{triangulation} of $P$ is a finite collection of lattice simplices, closed under taking faces, whose union is $P$ and whose pairwise intersections are common faces (possibly empty).
All triangulations considered in this paper have lattice vertices. 

A triangulation is \emph{unimodular} if, for each maximal simplex $\conv(v_0,\ldots,v_d)$, the vectors $v_1-v_0,\ldots,v_d-v_0$
form a basis of $\Z^d$. 
It is \emph{flag} if every set of pairwise adjacent vertices is the vertex set of a face, where two vertices are adjacent if they form an edge. 
Equivalently, A triangulation is flag precisely when every minimal non-face has cardinality $2$.
A triangulation is \emph{regular} if it is obtained by assigning heights to its vertices and projecting the lower faces of the resulting convex hull onto $\R^d$.
A lower face is the set of minimizers of a linear function with positive last coefficient.
A regular unimodular flag triangulation is called a \emph{quadratic triangulation}.
For a detailed treatment on triangulations, we refer to~\cite{DeLoera2010}.

Ferroni and Higashitani~\cite[Conjecture~3.28]{FH24} proposed the following conjecture (see also Liu~\cite[Question~10.2]{Liu26}).

\begin{conjecture}\label{conj:gal}
If a Gorenstein lattice polytope $P$ admits a quadratic triangulation, then the $h^*$-polynomial of $P$ is $\gamma$-positive.
\end{conjecture}

Ferroni and Higashitani were motivated to propose \cref{conj:gal} by the following classical Gal conjecture \cite[Conjecture~2.1.7]{Gal05}: the $h$-polynomial of every flag simplicial sphere is $\gamma$-positive (see \cref{sec:decomposition} for the definitions).
Recently, Choi~\cite[Theorem~1.2]{Choi26} proved Gal conjecture.
Ferroni and Higashitani~\cite[Section~3.3.2]{FH24} described \cref{conj:gal} as a special case of Gal's conjecture.
For a related discussion, see Davis, Higashitani, and Ohsugi~\cite[Section 1]{DHO26}.
However, there is no explicit derivation showing that Gal conjecture implies \cref{conj:gal}.

In this paper, we prove that the assumption of regularity in \cref{conj:gal} can be omitted.

\begin{theorem}\label{main:theorem}
Let $P$ be a Gorenstein lattice polytope. If $P$ admits a unimodular flag triangulation, then the $h^*$-polynomial of $P$ is $\gamma$-positive.
\end{theorem}

The flag condition in \cref{main:theorem} cannot be omitted.
For $d\geq2$, we consider the Gorenstein simplex $\conv(e_1,\ldots,e_d,-e_1-\cdots-e_d)$, where $e_1,\ldots,e_d$
are the standard basis vectors of $\R^d$. 
It admits a regular unimodular triangulation and has $h^*$-polynomial $1+t+\cdots+t^d$ (see Ferroni and Higashitani~\cite[Example~2.7 and Theorem~3.22]{FH24}).
Thus $\gamma_1=1-d<0$ by \eqref{intro:eq:gamma}.

On the other hand, even under the assumptions of \cref{conj:gal}, the coefficients of $h_P^*(t)$ need not be log-concave, i.e.,
the inequalities $(h_i^*)^2\geq h_{i-1}^*h_{i+1}^*$ need not hold for all $1\leq i\leq s-1$, where $s=\deg h_P^*$ and $h_i^*$ is
the coefficient of $t^i$ in $h_P^*(t)$.
Ferroni~\cite[Section~6, proof of Theorem~1.4]{Fer26} constructed a $75$-dimensional Gorenstein polytope $R_{12}$ of index four
admitting a quadratic triangulation for which $(h_2^*)^2<h_1^*h_3^*$.

Let $\mathcal T$ be a unimodular triangulation of a Gorenstein lattice polytope $P$. 
By Betke and McMullen~\cite[Theorem~2]{BM85}, we have $h_P^*(t)=h_{\mathcal T}(t)$ (see also Payne~\cite[Corollary~3.2]{Payne08}).
Here $h_{\mathcal T}(t)$ is the $h$-polynomial of $\mathcal T$, as defined in \eqref{eq:h}.
Since $\mathcal T$ triangulates a ball, Gal's conjecture does not apply directly to $\mathcal T$. 
Bruns and R\"omer~\cite[Corollary~8(i)]{BR07} proved that $h_P^*(t)$ coincides with the $h$-polynomial of a simplicial sphere. 
Their result does not ensure that this sphere is flag when $\mathcal T$ is flag.
Santos, Stump, and Welker~\cite[Section~1.4.4]{SSW17} pointed out this difficulty in their study of order polytopes.

In this paper, we give an explicit reduction of \cref{conj:gal} to Gal's conjecture. Our proof uses the links of certain interior
faces of the given triangulation $\mathcal T$. These links are simplicial spheres. If $\mathcal T$ is flag, then so are these links.

The paper is organized as follows.
In \cref{sec:partition}, we use a congruence modulo two to partition the lattice points in each dilate of $P$. 
In \cref{sec:decomposition}, from this partition, we obtain a decomposition of $h_P^*(t)$ in terms of the $h$-polynomials
of these links (see \cref{thm:decomposition}). 
In \cref{sec:proof}, we deduce a formula for the $\gamma$-coefficients and prove \cref{main:theorem}. 
As the examples in \cref{sec:examples} show, the links in the decomposition can all be flag even if the given triangulation is not flag.

\section{A partition of the lattice points in \texorpdfstring{$mP$}{mP}}\label{sec:partition}

Let $\mathcal T$ be a unimodular triangulation of a $d$-dimensional Gorenstein lattice polytope $P$ of index $r$. 
We set $s=d+1-r$. We identify each simplex of $\mathcal T$ with its vertex set and write $|F|$ for the number of vertices of a face $F$. A nonempty face $F$ is called an \emph{interior face} if $\conv(F)$ is not contained in the boundary of $P$. 
When no ambiguity arises, we sometimes identify a face $F$ with its vertex set.
For a subset $S$ of $\R^d$ and $m\geq0$, set $mS=\{mx\mid x\in S\}$.

We first recall the geometric characterization of Gorenstein polytopes (see Nill~\cite[Section~1.4]{Nill24}). 
For $d\geq1$, we write the defining inequality of each facet, i.e., each face of dimension $d-1$, in the form $\langle a,x\rangle\leq b$, where $b\in\Z$ and the coordinates of $a\in\Z^d$ are relatively prime. 
The polytope $P$ is \emph{Gorenstein} of index $r$ if and only if $rP$ contains an interior lattice point $u$ at lattice distance one from each of its facets, i.e.,
\begin{equation}\label{eq:distance}
 rb-\langle a,u\rangle=1
\end{equation}
for every such inequality. 
In this case, $u$ is the unique interior lattice point of $rP$. 
For $d=0$, we have $r=1$ and $P=\{u\}$.

Let $C$ denote the cone over $P$, i.e., $C=\{(x,m)\in\R^{d+1}\mid m\geq0,\ x\in mP\}$.
We set $c=(u,r)$ and $\Lambda=\Z^{d+1}$.
The lattice points of $C$ in the residue class of $c$ modulo $2$ satisfy the following identity.
\begin{equation}\label{eq:translate}
 C\cap(c+2\Lambda)=c+2(C\cap\Lambda)\subset\operatorname{int}(C).
\end{equation}
We now prove \eqref{eq:translate}. 
For $d\geq1$, the facets of $C$ are the cones over the facets of $P$. 
Hence $C$ is defined by the inequalities $\ell(x,m)=mb-\langle a,x\rangle\geq0$, where $\ell(c)=1$
by \eqref{eq:distance}. For $d=0$, the only inequality is $m\geq0$ and we take $\ell(x,m)=m$. For each $z\in\Lambda$,
we have
\[
\ell(c+2z)=1+2\ell(z).
\]
Since $\ell(z)$ is an integer, $\ell(c+2z)\geq0$ if and only if $\ell(z)\geq0$, in which case $\ell(c+2z)>0$. 
This proves \eqref{eq:translate}. 
In particular, for each nonnegative integer $m$, the map $x\mapsto u+2x$ is a bijection from $mP\cap\Z^d$ onto the lattice points of $(r+2m)P$ congruent to $u$ modulo $2$.

We next describe this residue class in each simplex of $\mathcal T$.
For $v\in\Z^d$, set $\widehat v=(v,1)$. 
If $\textrm{conv}(G)$ (where $G=\{v_0, v_1, \dots, v_d\}$) is a maximal simplex of $\mathcal T$, then the vectors $\widehat v_i$, $0\le i\le d$, form a basis of $\Lambda$. In fact, for any $v_i\in G$, the vectors $\widehat v-\widehat v_i=(v-v_i,0)$ with $v\in G\setminus\{v_i\}$ form a basis of $\Z^d\times\{0\}$ by unimodularity, and the last coordinate of $\widehat v_i$ is one.

Let $n$ be a positive integer and $y\in nP\cap\Z^d$. 
For any maximal simplex $\conv(G)$ with $\frac{y}{n}\in\conv(G)$, we have
\begin{equation}\label{eq:coordinates}
 y=\sum_{v\in G}a_vv,\qquad \sum_{v\in G}a_v=n,\qquad a_v\in\Z_{\geq0}\quad(v\in G).
\end{equation}
Indeed, the coordinates $a_v$ of $(y,n)$ in the above basis are integers. 
Their sum is $n$ by the last coordinate. As $\frac{y}{n}$ lies in $\conv(G)$, the coefficients $\frac{a_v}{n}$ in its
unique affine combination of the vertices of $G$ are nonnegative.
The vertices with $a_v>0$ form the smallest simplex containing $\frac{y}{n}$. 
Indeed, this point lies in the relative interior of their convex hull, i.e., the interior in its affine hull.
Since any two simplices meet in a common face, every simplex containing $\frac{y}{n}$ contains all these vertices. 
It follows from affine independence that their positive coefficients are also independent of the choice of $G$.

For an integer $m\geq0$ and $x\in mP\cap\Z^d$, we take $y=u+2x$ and $n=r+2m$ in
\eqref{eq:coordinates}. 
We have 
$$(y, n) = \sum_{v \in G} a_v \widehat{v}= c + 2(x, m) \equiv c \pmod{2}, \qquad a_v \in \mathbb{Z}_{\ge 0}.$$
Modulo $2$, each odd coefficient contributes one copy of its vertex and each even coefficient contributes none.
Thus the vertices with odd coefficients form a face $F$ satisfying
\begin{equation}\label{eq:parity}
 \sum_{v\in F}\widehat v\equiv c=(u,r) \pmod{2}.
\end{equation}
The last coordinate in \eqref{eq:parity} yields $|F|\equiv r\pmod{2}$. We shall see that $|F|\geq r$.
Accordingly, for each integer $i\geq0$, set
\begin{equation}\label{eq:faces}
 \mathcal F_i=\left\{F\in\mathcal T\ \middle|\ |F|=r+2i,\quad\sum_{v\in F}v\equiv u\pmod{2}\right\},
\end{equation}
where the congruence is understood coordinatewise. 
Since $|F|\leq d+1$, we have $\mathcal F_i=\varnothing$ for $i>\lfloor\frac{s}{2}\rfloor$. 
For $F\in\mathcal F_i$, define
\begin{equation}\label{eq:point}
 x_F=\frac{1}{2}\left(\sum_{v\in F}v-u\right).
\end{equation}
By \eqref{eq:faces}, $x_F$ is a lattice point.
The \emph{closed star} (denoted by $\operatorname{st}_{\mathcal{T}}(F)$) of $F$ in $\mathcal T$ consists of all faces of the simplices containing $F$. 
Let $S_F$ denote the union of these simplices, i.e.,
\[
 S_F=\bigcup_{\substack{G\in\mathcal T\text{ and } F\subseteq G}}\conv(G).
\]

In addition, we now prove $H \in \operatorname{st}_{\mathcal{T}}(F) \iff H \cup F \in \mathcal{T}$.
For necessity: Suppose $H\in\operatorname{st}_{\mathcal T}(F)$. By definition, there exists a simplex $G\in\mathcal T$ such that $F\subseteq G$ and $H\subseteq G$. Hence $H\cup F\subseteq G$. Since a simplicial complex is closed under taking subsets, it follows that $H\cup F\in\mathcal T$.
For sufficiency: Suppose $H\cup F\in\mathcal T$. One may simply take the larger simplex $G=H\cup F$. Then $G\in\mathcal T$ clearly contains $F$ ($F\subseteq H\cup F$), and $H$ is a face of $G$ ($H\subseteq H\cup F$, which automatically implies $H\in\mathcal T$). By definition, $H$ belongs to the closed star of $F$.

\begin{proposition}\label{prop:partition}
Every maximal simplex of $\mathcal T$ contains exactly one face in $\bigcup_{i=0}^{\lfloor\frac{s}{2}\rfloor}\mathcal F_i$.
For each $F\in\mathcal F_i$, the face $F$ is interior and $x_F\in iP$.
For every nonnegative integer $m$, the sets
$$x_F+(m-i)S_F,\qquad 0\leq i\leq m,\quad F\in\mathcal F_i,$$
are pairwise disjoint subsets of $mP$, and
\begin{equation}\label{eq:partition}
 mP\cap\Z^d=\bigsqcup_{i=0}^{m}\ \bigsqcup_{F\in\mathcal F_i} \Bigl(x_F+\bigl((m-i)S_F\cap\Z^d\bigr)\Bigr).
\end{equation}
\end{proposition}

\begin{proof}
When no ambiguity arises, we sometimes identify a face with its vertex set.
Let $G$ be a maximal simplex of $\mathcal T$. Since the vectors $\widehat v$ (where $v\in G$) form a basis of $\Lambda$, their reductions modulo $2$ form a basis over the field of two elements. 
Hence there is a unique subset $F$ of $G$ satisfying \eqref{eq:parity}.

For any face $F$ satisfying \eqref{eq:parity}, we have $\sum_{v\in F}\widehat v\in C\cap(c+2\Lambda)$. 
By \eqref{eq:translate}, this sum is in the interior of $C$ and can be written as $c+2z$ with $z\in C\cap\Lambda$. 
If $i$ is the last coordinate of $z$, then $i\geq0$ and $|F|=r+2i$. 
In particular, $F$ is nonempty. 
By \eqref{eq:faces} and \eqref{eq:point}, we have $F\in\mathcal F_i$ and $z=(x_F,i)$. 
Thus $x_F\in iP\cap\Z^d$, including $x_F=0$ when $i=0$. 
Moreover, the barycenter $\frac{1}{|F|}\sum_{v\in F}v$ lies in the interior of $P$, since the sum of the lifted vertices lies in the interior of $C$.
Since $\operatorname{conv}(F)$ contains a point lying in $\operatorname{int}(P)$, $F$ is an interior face.
Conversely, every member of $\mathcal F_i$ satisfies \eqref{eq:parity}.
Therefore, a face $F$ satisfies \eqref{eq:parity} if and only if $F \in \bigcup_{i=0}^{\lfloor s/2 \rfloor} \mathcal{F}_i$.
This proves the first two assertions.

Let $0\leq i\leq m$ and $F\in\mathcal F_i$. By convexity, we have $x_F+(m-i)S_F\subseteq iP+(m-i)P=mP$. 
For any point $x$ of this set, there is a maximal simplex $G$ containing $F$ such that $x-x_F\in(m-i)\conv(G)$. 
From \eqref{eq:point}, we obtain
\[
 u+2x=\sum_{v\in F}v+2(x-x_F).
\]
The right-hand side is a nonnegative linear combination of the vertices of $G$ with coefficient sum $|F|+2(m-i)=r+2m$ and with
positive coefficients at all vertices of $F$. This also holds for $m=i$, since $0S_F=\{0\}$. 
Thus the smallest simplex containing $\frac{u+2x}{r+2m}$ contains $F$. 
This smallest simplex contains at most one face satisfying \eqref{eq:parity}, as it lies in a maximal simplex.
It follows that the sets in the proposition are pairwise disjoint.

It remains to prove that these sets contain all lattice points of $mP$. 
For $x\in mP\cap\Z^d$, let $a_v$, $v\in G$, be as in \eqref{eq:coordinates} with $y=u+2x$ and $n=r+2m$. 
We obtain 
$$y=u + 2x = \sum_{v \in G} a_v v, \qquad \sum_{v \in G} a_v = r + 2m \quad (a_v \in \mathbb{Z}_{\ge 0}).$$
Set
\[
 F=\{v\in G\mid a_v\text{ is odd}\}.
\]
As shown above, $F$ satisfies \eqref{eq:parity} and hence belongs to some $\mathcal F_i$. 
After we remove one copy of each vertex of $F$, all remaining multiplicities are even. 
According to 
$$u + 2x = \sum_{v \in G} \left(2\left\lfloor \frac{a_v}{2} \right\rfloor + \mathbf{1}_{v \in F}\right) v = 2\sum_{v \in G} \left\lfloor \frac{a_v}{2} \right\rfloor v + \sum_{v \in F} v,$$
we have 
$$2x - \left(\sum_{v \in F} v - u\right) = 2\sum_{v \in G} \left\lfloor \frac{a_v}{2} \right\rfloor v\quad \text{and}\quad 
r + 2m = 2\sum_{v \in G} \left\lfloor \frac{a_v}{2} \right\rfloor + \vert{}F\vert{}.$$
It follows from \eqref{eq:point} that
\[
 x-x_F=\sum_{v\in G}\left\lfloor\frac{a_v}{2}\right\rfloor v, \qquad
 \sum_{v\in G}\left\lfloor\frac{a_v}{2}\right\rfloor =\frac{r+2m-|F|}{2}=m-i.
\]
Thus $i\leq m$ and $x-x_F$ is a lattice point of $(m-i)\conv(G)\subseteq(m-i)S_F$. If $i=m$, all the coefficients
in this last sum vanish and $x=x_F$. This proves \eqref{eq:partition}.
\end{proof}

\section{A decomposition of the \texorpdfstring{$h^*$}{h*}-polynomial}\label{sec:decomposition}

We keep the notation of \cref{sec:partition}. By \eqref{eq:partition}, the contribution of a face $F\in\mathcal F_i$ to the Ehrhart series of $P$ is determined by the lattice points in the dilates of $S_F$.
We shall express this contribution in terms of the link of $F$.

A \emph{simplicial complex} $K$ is a finite collection of finite sets, called \emph{faces}, which contains $\varnothing$ and is
closed under taking subsets. As for triangulations, $K$ is \emph{flag} if every set of pairwise adjacent vertices is a face,
where two vertices are adjacent if they form an edge.
As before, $|F|$ denotes the number of vertices of a face $F$.
The dimension of $K$ is the maximum of $|F|-1$ over all $F\in K$. If $\dim K=n-1$, the \emph{$h$-polynomial} of $K$ is defined by
\begin{equation}\label{eq:h}
 h_K(t)=\sum_{F\in K}t^{|F|}(1-t)^{n-|F|}.
\end{equation}
The \emph{geometric realization} of $K$ is obtained by representing its vertices by distinct standard basis vectors and taking the
union of the simplices corresponding to its faces.
A \emph{simplicial sphere} is a simplicial complex whose geometric realization is homeomorphic to a sphere. We regard $\{\varnothing\}$ as the $(-1)$-dimensional sphere, whose $h$-polynomial is $1$.
By the Dehn--Sommerville relations~\cite[Section~1.2]{Gal05}, the $h$-polynomial of a simplicial sphere of dimension $n-1$ is
palindromic of degree $n$.
We refer to \cite{stanley96} and \cite[Chapter 12]{RP.StanleyAC} for further relevant background on simplicial complexes.

For a face $F$ of $\mathcal T$, its \emph{link} is the simplicial complex
\[
 \lk_{\mathcal T}(F)=\{J\in\mathcal T\mid J\cap F=\varnothing,\ J\cup F\in\mathcal T\}.
\]
The maximal faces of $\lk_{\mathcal T}(F)$ are obtained by removing $F$ from the maximal simplices containing $F$. 
Thus $\dim\lk_{\mathcal T}(F)=d-|F|$. If $F$ is an interior face and $|F|\leq d$, its link is a simplicial sphere by Assarf, Joswig,
and Pfeifle~\cite[Observation~2.5]{AJP18}. If $|F|=d+1$, its link is $\{\varnothing\}$.

For an interior face $F$, the $h$-polynomial of its link is palindromic of degree $d+1-|F|$ and has constant term one.
Thus the lowest and highest degrees of $t^ih_{\lk_{\mathcal T}(F)}(t)$ are $i$ and $i+d+1-|F|$, respectively. 
Its coefficients are symmetric about $\frac{s}{2}$ if and only if
\[
 2i+d+1-|F|=s,\qquad\text{i.e.,}\qquad |F|=r+2i.
\]
This is precisely the cardinality condition in \eqref{eq:faces}.

\begin{theorem}\label{thm:decomposition}
Let $\mathcal T$ be a unimodular triangulation of a $d$-dimensional Gorenstein lattice polytope $P$ of index $r$. 
Set $s=d+1-r$. For each integer $i\geq0$, every member of $\mathcal F_i$ is an interior face of $\mathcal T$. 
Moreover,
\begin{equation}\label{eq:decomposition}
 h_P^*(t)=\sum_{i=0}^{\lfloor\frac{s}{2}\rfloor} t^i\sum_{F\in\mathcal F_i}h_{\lk_{\mathcal T}(F)}(t).
\end{equation}
\end{theorem}

\begin{proof}
By \cref{prop:partition}, it suffices to determine the generating function for the numbers of lattice points in the dilates of $S_F$. Each face of the closed star of $F$ can be written uniquely as $A\cup J$, where $A\subseteq F$ and $J\in\lk_{\mathcal T}(F)$.
Indeed, a face $H$ belongs to the closed star if and only if $H\cup F\in\mathcal T$, in which case $A=H\cap F$ and $J=H\setminus F$.
For $n\geq1$, we count the lattice points $y$ of $nS_F$ according to the smallest face containing $\frac{y}{n}\in S_F$. 
It is clear that the smallest face containing $\frac{y}{n}$ lies in $\operatorname{st}_{\mathcal{T}}(F)$.

We now choose a maximal simplex $G$ containing $H$, and write $y$ as in \eqref{eq:coordinates}:
\[y=\sum_{v\in G}a_v v,\qquad a_v\in\mathbb Z_{\ge 0}, \qquad \sum_{v\in G}a_v=n.
\]
By the preceding result, the set of vertices $v$ with $a_v>0$ is precisely the smallest face $H=A\cup J$; all remaining coefficients are zero. Moreover, these positive integer coefficients are uniquely determined and do not depend on $G$. Hence each such $y$ corresponds uniquely to an assignment $(a_v)_{v\in A\cup J}$ of positive integers to the vertices of $A\cup J$, satisfying
$$\sum_{v\in A\cup J}a_v=n.$$

Conversely, given any positive integers $(a_v)_{v\in A\cup J}\in\mathbb Z_{\ge1}^{\lvert A\cup J\rvert}$ satisfying
$\sum_{v\in A\cup J}a_v=n$.
Set $y=\sum_{v\in A\cup J}a_v v$.
First, each $a_v$ is an integer and each $v$ is a lattice point, so $y\in\mathbb Z^d$. 
Second, dividing both sides by $n$ yields
$$\frac{y}{n}=\sum_{v\in A\cup J}\frac{a_v}{n}v,$$
where every weight $\frac{a_v}{n}$ is positive and the weights sum to $1$. This shows precisely that $\frac{y}{n}$ lies in the relative interior of $\operatorname{conv}(A\cup J)$. Two consequences follow immediately: (i) $\frac{y}{n}\in\operatorname{conv}(A\cup J)\subseteq S_F$, hence $y\in nS_F\cap\mathbb Z^d$; and (ii) since $\frac{y}{n}$ lies in the relative interior of $\operatorname{conv}(A\cup J)$, the smallest face containing $\frac{y}{n}$ is exactly $A\cup J$.

Therefore, the points corresponding to a nonempty face $A\cup J\in \operatorname{st}_{\mathcal{T}}(F)$ are in
bijection with the assignments of positive integers to its vertices with sum $n$. 
For every nonempty face $H=A\cup J$, the number of lattice points in $nS_F\cap\mathbb Z^d$ whose minimal face is $H$ is precisely the number of positive integer solutions to
$$\sum_{v\in H}a_v=n,\qquad a_v\in\mathbb Z_{\ge 1}.$$
Thus each vertex contributes a factor $\sum_{k=1}^{\infty}t^k=\frac{t}{1-t}$.
The empty face accounts for the unique lattice point of $0S_F$.
Since $\dim\lk_{\mathcal T}(F)=d-|F|$, it follows from \eqref{eq:h} that
\begin{align*}
 \sum_{n=0}^{\infty}\#(nS_F\cap\Z^d)t^n
 &=\sum_{H \in \operatorname{st}_{\mathcal{T}}(F)} \left(\frac{t}{1-t}\right)^{\vert{}H\vert{}}
 =\sum_{A\subseteq F}\left(\frac{t}{1-t}\right)^{|A|}\sum_{J\in\lk_{\mathcal T}(F)}\left(\frac{t}{1-t}\right)^{|J|}\\
 &=\left(1+\frac{t}{1-t}\right)^{|F|}\frac{h_{\lk_{\mathcal T}(F)}(t)}{(1-t)^{d+1-|F|}}
 =\frac{h_{\lk_{\mathcal T}(F)}(t)}{(1-t)^{d+1}}.
\end{align*}
For $F\in\mathcal F_i$, the translation by $x_F$ preserves the number of lattice points, and the dilate $nS_F$ occurs in
\eqref{eq:partition} for $m=n+i$. 
Thus the contribution of $F$ has a factor $t^i$. By \eqref{intro:eq:ehrhart} and \eqref{eq:partition}, we obtain
\[
 \frac{h_P^*(t)}{(1-t)^{d+1}}
 =\sum_{i=0}^{\lfloor\frac{s}{2}\rfloor}t^i \sum_{F\in\mathcal F_i}\sum_{n=0}^{\infty}\#(nS_F\cap\Z^d)t^n
 =\sum_{i=0}^{\lfloor\frac{s}{2}\rfloor}t^i \sum_{F\in\mathcal F_i}\frac{h_{\lk_{\mathcal T}(F)}(t)}{(1-t)^{d+1}}.
\]
This proves \eqref{eq:decomposition}.
\end{proof}

\begin{remark}\label{RemarkTTT}
The equality in \eqref{eq:translate} is equivalent to $(C-\frac{c}{2})\cap\Lambda=C\cap\Lambda$. This is a special case
of Bruns's criterion~\cite[Section~1]{Bru05} (see also Higashitani, Murai, and Yoshinaga~\cite[Proposition~3.5]{HMY25}).
Indeed, each primitive facet form $\ell$ of $C$ satisfies $\ell(-\frac{c}{2})=-\frac{1}{2}$ and $\ell(0)=0$.
Both values have ceiling zero.

The decomposition in \eqref{eq:decomposition} can also be obtained from Stapledon's weighted version~\cite[Example~2.7 and Eq.~(15)]{Stap08} of the formula of Betke and McMullen~\cite[Theorem~1]{BM85}.
For related formulas, see \cite[Corollary~3.1]{Payne08} and \cite[Example~4.13 and Remarks~4.16 and~4.17]{Stap17}.
We briefly describe this process.
We set $B_{\varnothing}=\{0\}$ and, for $F\in\mathcal T$ with $F\ne\varnothing$,
\[
 B_F=\left\{\sum_{v\in F}\lambda_v\widehat v\ \middle|\ 0<\lambda_v<2\ \text{for all }v\in F\right\}.
\]
Let $L$ be either $2\Lambda+\Z c$ or $2\Lambda$. For the cones over the simplices of $\mathcal T$, we choose $2\widehat v$ on
each ray. This choice is valid in both lattices, since Stapledon~\cite[Section~2]{Stap08} allows positive integral multiples
of the primitive ray generators. 
In his notation, we have $\psi(x,m)=\frac{m}{2}$ and take $\lambda=0$. 
With both variables in \cite[Example~2.7]{Stap08} equal to $t^2$, a point $(x,m)$ contributes $(t^2)^{\psi(x,m)}=t^m$. 
Hence the first identity in the \cite[proof of Proposition~2.13 and Eq.~(15)]{Stap08} yield
\[
 (1-t^2)^{d+1}\sum_{(x,m)\in C\cap L}t^m =\sum_{F\in\mathcal T} h_{\lk_{\mathcal T}(F)}(t^2) \sum_{(x,m)\in B_F\cap L}t^m.
\]

Here the $h$-polynomial associated to the cone over $F$ is $h_{\lk_{\mathcal T}(F)}(t)$, since the cones containing it
correspond to the faces $J$ of the link via $J\mapsto F\cup J$, with dimension difference $|J|$.

We subtract the identity for $2\Lambda$ from that for $2\Lambda+\Z c$. 
Since $\ell(c)=1$, we have $c\notin2\Lambda$ and hence $(2\Lambda+\Z c)\setminus 2\Lambda=c+2\Lambda$.
By \eqref{eq:translate} and \eqref{intro:eq:ehrhart}, the left-hand side of the resulting identity is $t^rh_P^*(t^2)$.
On the right-hand side, the terms for $\varnothing$ cancel.
If $F\ne\varnothing$, the vectors $\widehat v$, $v\in F$, are part of a basis of $\Lambda$. 
Thus each coefficient $\lambda_v$ of a lattice point of $B_F$ in $\Lambda$ is an integer and hence equals one. 
The only such point is $\sum_{v\in F}\widehat v$.
It belongs to $c+2\Lambda$ precisely when \eqref{eq:parity} holds.
Each $F\in\mathcal F_i$ therefore contributes $t^{r+2i}h_{\lk_{\mathcal T}(F)}(t^2)$. 
After cancelling $t^r$ and replacing $t^2$ by $t$, we obtain \eqref{eq:decomposition}.
\end{remark}

\section{The \texorpdfstring{$\gamma$}{gamma}-coefficients}\label{sec:proof}

Let $\mathcal T$ be a unimodular triangulation of a $d$-dimensional Gorenstein lattice polytope $P$ of index $r$ and let $s=d+1-r$.

The space of polynomials satisfying $t^sf(t^{-1})=f(t)$ has dimension $\lfloor\frac{s}{2}\rfloor+1$, since the coefficients of degrees $0$ through $\lfloor\frac{s}{2}\rfloor$ determine the others and can be chosen freely. 
The polynomials $t^j(1+t)^{s-2j}$ with $0\leq j\leq\lfloor\frac{s}{2}\rfloor$ belong to this space
and have lowest terms of distinct degrees. Hence they form a basis. 
This proves the existence and uniqueness of the expansion in \eqref{intro:eq:gamma}.

We denote the $\gamma$-coefficients of $h_P^*(t)$ and $h_K(t)$ by $\gamma_j(P)$ and $\gamma_j(K)$, respectively, whenever the
corresponding polynomials are palindromic.

\begin{corollary}\label{cor:gamma}
For each integer $0\leq j\leq\lfloor\frac{s}{2}\rfloor$, we have
\[
 \gamma_j(P)=\sum_{i=0}^{j}\sum_{F\in\mathcal F_i} \gamma_{j-i}(\lk_{\mathcal T}(F)).
\]
In particular, if $\lk_{\mathcal T}(F)$ is flag for every $0\leq i\leq\lfloor\frac{s}{2}\rfloor$ and every $F\in\mathcal F_i$,
then $h_P^*(t)$ is $\gamma$-positive.
\end{corollary}
\begin{proof}
By \cref{thm:decomposition}, each $F\in\mathcal F_i$ is an interior face. 
Thus $\lk_{\mathcal T}(F)$ is a simplicial sphere of dimension $d-|F|=s-2i-1$. 
By the Dehn--Sommerville relations, its $h$-polynomial is palindromic of degree $s-2i$. 
Consequently, the coefficients of $t^ih_{\lk_{\mathcal T}(F)}(t)$ are symmetric about $\frac{s}{2}$ for every $i$. 
More precisely, we have
\begin{align*}
 t^ih_{\lk_{\mathcal T}(F)}(t)
 =\sum_{k=0}^{\lfloor\frac{s-2i}{2}\rfloor}\gamma_k(\lk_{\mathcal T}(F))t^{i+k}(1+t)^{s-2i-2k}
 =\sum_{j=i}^{\lfloor\frac{s}{2}\rfloor}\gamma_{j-i}(\lk_{\mathcal T}(F))t^j(1+t)^{s-2j},
\end{align*}
where the last equality follows by setting $j=i+k$.
For fixed $j$, only the indices $0\leq i\leq j$ occur.
The equality now follows from \eqref{eq:decomposition} and the uniqueness of the expansion in \eqref{intro:eq:gamma}.

Suppose that each of these links is flag. 
By Choi~\cite[Theorem~1.2]{Choi26}, the $h$-polynomial of every flag simplicial sphere of nonnegative dimension is $\gamma$-positive. The $h$-polynomial of the $(-1)$-dimensional sphere is $1$.
Thus every summand in the formula for $\gamma_j(P)$ is nonnegative.
\end{proof}

\begin{proof}[Proof of \cref{main:theorem}]
Let $\mathcal T$ be a unimodular flag triangulation of $P$.
For each face $F$ of $\mathcal T$, we consider its link 
\[
\lk_{\mathcal T}(F)=\{J\in\mathcal T\mid J\cap F=\varnothing,\ J\cup F\in\mathcal T\}.
\]
If $J$ is a set of pairwise adjacent vertices in $\lk_{\mathcal T}(F)$, then the vertices of $F\cup J$ are pairwise adjacent in $\mathcal T$. The reason for this is as follows:
Let $x,y\in F\cup J$ be distinct vertices. We show that $\{x,y\}\in\mathcal T$. We distinguish three cases.
If $x,y\in F$, then $\{x,y\}\subseteq F$. Since $F\in\mathcal T$ and $\mathcal T$ is closed under taking subsets, $\{x,y\}\in\mathcal T$.
If $x,y\in J$, then $\{x,y\}\in\operatorname{lk}_{\mathcal T}(F)$, because the vertices in $J$ are pairwise adjacent in $\operatorname{lk}_{\mathcal T}(F)$ by assumption. As every face of the link is a face of $\mathcal T$, we obtain $\{x,y\}\in\mathcal T$.
Finally, suppose $x\in F$ and $y\in J$. Since $\{y\}\in\operatorname{lk}_{\mathcal T}(F)$, the definition of the link yields $F\cup\{y\}\in\mathcal T$. As $\{x,y\}\subseteq F\cup\{y\}$ and $\mathcal T$ is closed under taking subsets, it follows that $\{x,y\}\in\mathcal T$.

Since $\mathcal T$ is flag, we have $F\cup J\in\mathcal T$ and hence $J\in\lk_{\mathcal T}(F)$. 
Therefore, the link $\lk_{\mathcal T}(F)$ is flag. 
The assertion now follows from \cref{cor:gamma}.
\end{proof}

We next consider the terms for $i=0$ and $i=1$ in
\eqref{eq:decomposition}. For a simplicial complex $K$, let $V(K)$
denote its vertex set.

\begin{corollary}\label{cor:sigma}
Let $\sigma$ be the smallest simplex of $\mathcal T$ containing
$\frac{u}{r}$. Then $\mathcal F_0=\{\sigma\}$ and
$\sum_{v\in\sigma}v=u$. Moreover, the map $F\mapsto x_F$ is a
bijection from $\mathcal F_1$ onto
\[
 V(\mathcal T)\setminus
 \bigl(\sigma\cup V(\lk_{\mathcal T}(\sigma))\bigr).
\]
We have $h_P^*(t)=h_{\lk_{\mathcal T}(\sigma)}(t)$ if and only if
every maximal simplex of $\mathcal T$ contains $\sigma$.
\end{corollary}
\begin{proof}
For $m=0$, the left-hand side of \eqref{eq:partition} consists of the origin. 
Each member of $\mathcal F_0$ contributes one point, so that $\mathcal F_0$ consists of a single face $F$. 
Since $x_F=0$, we have $\sum_{v\in F}v=u$. As $|F|=r$ ($i=0$ in \eqref{eq:faces}), the point $\frac{u}{r}=\frac{1}{\vert{}F\vert{}} \sum_{v \in F} v$ is the barycenter of $F$. 
Hence the point $\frac{u}{r}$ lies in the relative interior of $\operatorname{conv}(F)$.
Hence $F=\sigma$. Therefore, we obtain $\mathcal F_0=\{\sigma\}$ and $\sum_{v\in\sigma}v=u$.

For $m=1$, it follows from \eqref{eq:partition} that
\[
 P\cap\Z^d=(S_\sigma\cap\Z^d)\ \sqcup\ \bigsqcup_{F\in\mathcal F_1}\{x_F\}.
\]
By \eqref{eq:coordinates} with $n=1$, the only lattice points of each simplex are its vertices. 
Hence $P\cap\Z^d=V(\mathcal T)$ and $S_\sigma\cap\Z^d=\sigma\cup V(\lk_{\mathcal T}(\sigma))$.
This proves the bijection.

We know that $\bigcup_{i=0}^{\lfloor s/2 \rfloor} \mathcal{F}_i=\{\sigma\}\cup\bigcup_{i \ge 1} \mathcal{F}_i$.
By \cref{prop:partition}, every maximal simplex contains $\sigma$ if and only if $\mathcal F_i=\varnothing$ for all $i\geq1$.
In this case, \eqref{eq:decomposition} reduces to 
$$h_P^*(t)= h_{\operatorname{lk}_{\mathcal{T}}(\sigma)}(t) + \sum_{i=1}^{\lfloor \frac{s}{2} \rfloor} t^i \sum_{F \in \mathcal{F}_i} h_{\operatorname{lk}_{\mathcal{T}}(F)}(t)=h_{\lk_{\mathcal T}(\sigma)}(t).$$
Conversely, if this equality holds, we set $t=1$ in \eqref{eq:decomposition}. 
By \eqref{eq:h}, the value at $1$ of the $h$-polynomial of each link is the number of its faces of maximum dimension, which is
positive. Hence $\mathcal F_i=\varnothing$ for all $i\geq1$.
This completes the proof.
\end{proof}

If $r=1$ and every maximal simplex contains $u$, then $\sigma=\{u\}$ and $h_P^*(t)=h_{\lk_{\mathcal T}(\{u\})}(t)$ by
\cref{cor:sigma}. For quadratic triangulations, see also Ohsugi and Tsuchiya~\cite[Section~2]{OT21}.

\begin{corollary}\label{cor:comparison}
If $s\geq2$, then
\[
\gamma_1(P)=\gamma_1(\lk_{\mathcal T}(\sigma))+\#\mathcal F_1.
\]
Let $1\leq j\leq\lfloor\frac{s}{2}\rfloor$. 
If $\lk_{\mathcal T}(F)$ is flag for all $F\in\mathcal F_i$ with $1\leq i<j$, then
$$\gamma_j(P)\geq\gamma_j(\lk_{\mathcal T}(\sigma))+\#\mathcal F_j.$$
Moreover, if $\mathcal T$ is flag and $s\geq2$, then $\gamma_1(P)=\gamma_1(\lk_{\mathcal T}(\sigma))$ if and only if
every maximal simplex of $\mathcal T$ contains $\sigma$.
\end{corollary}
\begin{proof}
By \cref{cor:sigma}, the summand for $i=0$ in \cref{cor:gamma} is $\gamma_j(\lk_{\mathcal T}(\sigma))$. 
For $i=j$, each member of $\mathcal F_j$ contributes $1$ since the constant term of the $h$-polynomial of its link is $1$. 
These are all the terms for $j=1$. 
Thus, we obtain $\gamma_1(P)=\gamma_1(\lk_{\mathcal T}(\sigma))+\#\mathcal F_1$.
For $j\geq2$, the remaining terms are nonnegative under the stated flag assumption by the proof of \cref{cor:gamma}.
Therefore, we have 
$$\gamma_j(P)\geq\gamma_j(\lk_{\mathcal T}(\sigma))+\#\mathcal F_j.$$

Suppose that $\mathcal T$ is flag and $s\geq2$.
By the first equality, the two values of $\gamma_1$ coincide if and only if $\mathcal F_1=\varnothing$. 
In this case, by \cref{cor:sigma}, every vertex outside $\sigma$ belongs to its link.
Thus for each maximal simplex $G$ of $\mathcal T$, the vertices of $G\cup\sigma$ are pairwise adjacent. 
Since $\mathcal T$ is flag, $G\cup\sigma$ is a face, whence $\sigma\subseteq G$ by maximality.
Conversely, if every maximal simplex contains $\sigma$, then by \cref{cor:sigma} the two $h$-polynomials coincide and so do their
$\gamma$-coefficients.
\end{proof}

\section{Examples}\label{sec:examples}

\begin{example}
We first illustrate \eqref{eq:decomposition} for the product of two triangles. Let
\[
 P=\{(x_1,x_2,y_1,y_2)\in\R^4\mid 0\leq x_1\leq x_2\leq1,\quad 0\leq y_1\leq y_2\leq1\}.
\]
For $m\geq1$, an interior lattice point of $mP$ satisfies $0<x_1<x_2<m$ and $0<y_1<y_2<m$.
Thus the index $r=3$ and $u=(1,2,1,2)$. 
All six facet inequalities satisfy \eqref{eq:distance}, so that $P$ is Gorenstein and $s=2$.

For $0\leq i,j\leq2$, let $v_{ij}$ be the vertex of $P$ whose first and last pairs of coordinates have $i$ and $j$ ones,
respectively. Thus,
\begin{align*}
v_{00}&=(0,0,0,0),\quad v_{01}=(0,0,0,1),\quad v_{02}=(0,0,1,1),\quad v_{10}=(0,1,0,0),\quad v_{11}=(0,1,0,1),
\\ v_{12}&=(0,1,1,1),\quad v_{20}=(1,1,0,0),\quad v_{21}=(1,1,0,1),\quad v_{22}=(1,1,1,1).
\end{align*}
We subdivide $P$ according to the $6$ possible orders of its four coordinates subject to $x_1\leq x_2$ and
$y_1\leq y_2$. 
Each order defines a simplex of the form $0\leq z_1\leq z_2\leq z_3\leq z_4\leq1$, where the $z_k$ are the four coordinates in the given order. 
Two such simplices meet in a common face, since coordinates occurring in opposite orders must be equal. 
The successive vertices from $v_{00}$ to $v_{22}$ differ by distinct standard basis vectors. 
Hence this triangulation $\mathcal T$ is unimodular.

The maximal simplices correspond to the paths from $(0,0)$ to $(2,2)$ with steps $(1,0)$ and $(0,1)$, where $(i,j)$ stands for
$v_{ij}$. 
Indices on a common path are comparable in the coordinatewise order: $(a, b) \le (c, d) \iff a \le c \text{ and } b \le d$.
Conversely, any set of pairwise comparable indices can be arranged in increasing order and joined by such
steps, with the path extended to both endpoints. Hence $\mathcal T$ is flag.

We have $\sigma=\{v_{00},v_{11},v_{22}\}$, since the sum of these three vertices is $u$. 
A path through $(1,1)$ passes through one of $(1,0),(0,1)$ and one of $(2,1),(1,2)$, and all four choices are possible. 
We obtain four maximal faces (four edges) of $\operatorname{lk}_{\mathcal{T}}(\sigma)$:
\[
\{v_{01},v_{12}\},\quad\{v_{01},v_{21}\},\quad\{v_{10},v_{12}\},\quad\{v_{10},v_{21}\}.
\]
Thus $\lk_{\mathcal T}(\sigma)$ is a cycle of length $4$ (i.e., $v_{01} - v_{12} - v_{10} - v_{21} - v_{01}$), whose $h$-polynomial is $(1-t)^2+4t(1-t)+4t^2=(1+t)^2$.

The two paths avoiding $(1,1)$ correspond to $\{v_{00},v_{10},v_{20},v_{21},v_{22}\}$ and $\{v_{00},v_{01},v_{02},v_{12},v_{22}\}$.
By \cref{prop:partition}, these are precisely the members of $\mathcal F_1$, since $r+2=5$. 
By \eqref{eq:point}, their images under the bijection in \cref{cor:sigma} are $v_{20}$ and $v_{02}$, respectively.
Since both links are $\{\varnothing\}$, it follows from \cref{thm:decomposition,cor:comparison} that
\[
 h_P^*(t)=(1+t)^2+2t=1+4t+t^2,\qquad \gamma_1(P)-\gamma_1(\lk_{\mathcal T}(\sigma))=2.
\]
\end{example}

The following example shows that the hypotheses of \cref{cor:gamma} are strictly weaker than those of \cref{main:theorem}: even if the entire triangulation $\mathcal T$ is not flag, the $\gamma$-positivity of $h_P^*(t)$ still follows directly provided that the links of the particular interior faces $F\in\mathcal F_i$ occurring in the decomposition \eqref{eq:decomposition} are all flag.

\begin{example}
Let $P=[-1,1]^3$. Each facet is at lattice distance one from the origin. 
Hence $P$ is Gorenstein with $r=1$, $u=(0,0,0)$ and $s=3$. 
We first triangulate the unit cube $Q=[0,1]^3$. 
Let $e_1,e_2,e_3$ be the standard basis vectors of $\R^3$ and let $b=(1,1,1)$.
The plane $x_1+x_2+x_3=1$ cuts off the tetrahedron $\conv(0,e_1,e_2,e_3)$ from $Q$. 
We consider the remaining polytope $Q' = \{x \in Q \mid x_1 + x_2 + x_3 \ge 1\}$.
The facets of $Q'$ which do not contain $e_1$ are the triangle $\conv(e_2,e_3,e_2+e_3)$ and the two squares in the planes $x_2=1$ and $x_3=1$. 
For $i=2,3$, we subdivide the square in $x_i=1$ by the diagonal $[e_i,b]$.
This subdivides the $3$ facets not containing $e_1$ into $5$ base triangles.

We take the convex hull of $e_1$ and each of the $5$ resulting triangles. 
These tetrahedra triangulate the remaining polytope.
Indeed, each ray from $e_1$ through another point of the polytope leaves it at a point of a facet not containing $e_1$. 
The last point on the ray is unique, so that the tetrahedra meet along common faces. 
The triangle $\conv(e_1,e_2,e_3)$ is a face of the tetrahedron over $\conv(e_2,e_3,e_2+e_3)$. 
Thus the six tetrahedra form a triangulation of $Q$. 
Each has volume $\frac{1}{6}$, since its base has area $\frac{1}{2}$ and its height is one. 
According to $\operatorname{vol} = \frac{1}{3!} \vert{}\det(v_1-v_0, v_2-v_0, v_3-v_0)\vert{}$, the absolute
value of the determinant of its three edge vectors at a vertex is therefore $3!\cdot\frac{1}{6}=1$, so that it is unimodular.

We reflect this triangulation in the coordinate planes. 
Since each reflection fixes the common square pointwise, we obtain a unimodular triangulation $\mathcal T$ of $P$. 
The vertices $e_2,e_3,b$ are pairwise adjacent. 
They do not form a triangle, since $Q$ is the only cube containing $b$ and none of the five base triangles contains all three vertices. Thus $\mathcal T$ is not flag.

In this case, $\sigma=\{(0,0,0)\}$. The $8$ tetrahedra containing the origin are the reflections of $\conv(0,e_1,e_2,e_3)$. 
Thus $\lk_{\mathcal T}(\sigma)$ is the boundary of an octahedron.
Its faces are precisely the sets containing at most one vertex from each of the pairs $\{e_i,-e_i\}$, $1\leq i\leq3$. 
Hence this link is flag and its $h$-polynomial is 
$$h_{\operatorname{lk}_{\mathcal{T}}(\sigma)}(t) = \sum_{J \in \operatorname{lk}_{\mathcal{T}}(\sigma)} t^{\vert{}J\vert{}}(1-t)^{3 - \vert{}J\vert{}}=\prod_{i=1}^3 \bigl((1-t) + 2t\bigr) = (1+t)^3$$
by \eqref{eq:h}. 
By \cref{cor:sigma}, we have $\#\mathcal F_1= \vert{}V(\mathcal{T})\vert{} - \vert{}\sigma \cup V(\operatorname{lk}_{\mathcal{T}}(\sigma))\vert{}=27-1-6=20$.
For any $F\in\mathcal{F}_1$, it follows from \eqref{eq:faces} that $\lvert F\rvert=r+2\cdot 1=3$.
From \cref{thm:decomposition}, each member of $\mathcal F_1$ is an interior triangle, whose link is a $0$-dimensional sphere. 
It consists of two isolated vertices and is flag. 
Moreover, its $h$-polynomials is $1 \cdot (1-t)^1 + 2 \cdot t(1-t)^0= 1 + t$.
Thus the given triangulation satisfies the weaker hypothesis of \cref{cor:gamma}.
By \eqref{eq:decomposition}, we have
\[
h_P^*(t)=(1+t)^3+20t(1+t).
\]
\end{example}






\vspace{4mm}
\noindent
{\small \textbf{Acknowledgments:}}
Feihu Liu was partially supported by the Postdoctoral Fellowship Program and China Postdoctoral Science Foundation (Grant No. BX2026002).

\vspace{2mm}
\noindent{\small \textbf{Declaration of AI Assistance:}}

During the preparation of this work, the authors used ChatGPT (GPT-6.3 Astra) to assist with checking the correctness of some mathematical results and with English language editing. The authors used ChatGPT to help them understand Choi's paper \cite{Choi26}. This enabled them to discover that the regularity condition in \cref{conj:gal} can be omitted. In addition, ChatGPT suggested the content of \cref{RemarkTTT}. All AI-assisted arguments were independently verified and revised by the authors. The authors take full responsibility for the content of this manuscript.

\begingroup
\small
\setlength{\bibsep}{4pt plus 1pt minus 1pt}

\endgroup

\end{document}